\documentclass[10pt]{article}
\usepackage{arxiv}
\usepackage[T1]{fontenc}
\usepackage{amsmath,amssymb,amsthm}
\usepackage{microtype}
\usepackage{graphicx,xcolor,tikz}
\usepackage{pgfplots,xfp}
\usetikzlibrary{arrows.meta,calc}
\usepackage{enumitem}
\usepackage{hyperref}
\definecolor{linkblue}{HTML}{183F70}
\definecolor{valley}{HTML}{174E7D}
\definecolor{mist}{HTML}{EDF6FA}
\definecolor{sea}{HTML}{006F72}
\definecolor{rust}{HTML}{AA421E}
\definecolor{gold}{HTML}{FFCA61}
\hypersetup{colorlinks=true,citecolor=linkblue,linkcolor=linkblue,urlcolor=linkblue,
  pdftitle={Nonconvergent Nesterov Trajectories for Smooth Convex Objectives},
  pdfauthor={Peyman Morteza}}
\newcommand{\R}{\mathbb R}
\newcommand{\E}{\mathcal E}
\newcommand{\ip}[2]{\langle #1,#2\rangle}
\newcommand{\intr}{\operatorname{int}}
\newcommand{\dist}{\operatorname{dist}}

\newcommand{\sgn}{\operatorname{sgn}}
\DeclareMathOperator*{\argmin}{arg\,min}
\newtheorem{theorem}{Theorem}[section]
\newtheorem{lemma}[theorem]{Lemma}
\newtheorem{proposition}[theorem]{Proposition}
\newtheorem{corollary}[theorem]{Corollary}
\theoremstyle{remark}
\newtheorem{remark}[theorem]{Remark}
\numberwithin{equation}{section}
\title{Nonconvergent Nesterov Trajectories for Smooth \\ Convex Objectives}
\vspace{-0.5em}
\begin{document}
\author{%
  Peyman Morteza\\
  Department of Computer Sciences\\
  University of Wisconsin--Madison\\
\texttt{peyman@cs.wisc.edu}
}
\date{\mbox{}}
\maketitle
\vspace{-2em}
\begin{abstract}
For every $0<\alpha<3$, we construct a smooth, convex function
$f:\R^2\to\R$ such that both $f$ and its gradient are globally Lipschitz.
The minimizers of $f$ form a line segment, and a bounded Nesterov trajectory has this entire segment as its set of accumulation
points, while its velocity and objective values converge to zero. We also construct a smooth convex objective with the same Lipschitz
properties for which the minimizers form a ray and the trajectory
escapes to infinity. Our results show that $\alpha=3$ is the sharp threshold for
universal point convergence of Nesterov flow even for smooth convex
objectives with globally Lipschitz gradients and compact minimizer sets.%
\footnote{The author developed the main idea behind the
construction described in Section~\ref{sec:intro}. The technical proofs were developed with the assistance of Astra
(OpenAI) and were carefully reviewed and refined
by the author. The author takes full responsibility for the content and correctness
of this paper.}
\end{abstract}
\section{Introduction}\label{sec:intro}
Consider the generalized Nesterov flow with damping parameter $\alpha>0$
\begin{equation}\label{eq:ode}
 \ddot X(t)+\frac{\alpha}{t}\dot X(t)+\nabla f(X(t))=0,\qquad
 t>0,\qquad X(0)=X_0,\quad \dot X(0)=0,
\end{equation}
where $f$ is a $C^{1}$, convex function. A regular solution is a trajectory
$X\in C^1([0,\infty),\R^2)\cap C^2((0,\infty),\R^2)$
satisfying \eqref{eq:ode}. A longstanding question about Nesterov flow is whether
the trajectory converges to a minimizer whenever the objective
is convex and admits a minimizer. Point convergence was
obtained for $\alpha>3$ in \cite{Attouch2018}, and the
critical case $\alpha=3$ was recently settled in
\cite{JangRyu2026}. In \cite{Morteza2026}, we showed that point
convergence can fail for every $0<\alpha<3$. In
the counterexamples constructed in \cite{Morteza2026}, the trajectory escapes to
infinity and the minimizer set is unbounded. Moreover, for
$2<\alpha<3$, the gradient of the objective is not locally
Lipschitz along the minimizing ray (see \cite [Remark 3.2]{Morteza2026}). In this paper, we show that point convergence can fail even
when the objective is smooth, has a globally Lipschitz gradient,
and admits a compact set of minimizers. For every $0 <\alpha<3$, we construct a smooth convex
objective with a globally Lipschitz gradient whose minimizers
form a line segment. Surprisingly, the associated
Nesterov trajectory visits arbitrarily small neighborhoods of
both endpoints infinitely often, while its velocity converges
to zero. Therefore, every point of the segment is an
accumulation point of the trajectory. Our main result is the following.

\begin{theorem}\label{thm:main}
For every $0<\alpha<3$, there exists a convex function
$f\in C^\infty(\R^2)$ with
$$
 \min_{\R^2} f=0,\qquad \argmin f=[-1,1]\times\{0\},\qquad
 \sup_{z\in\R^2}\|D^k f(z)\|<\infty\quad(k\ge1).
$$
For initial position $X_0=(0,1/2)$, the unique global regular solution $X=(x,y)$ of \eqref{eq:ode}
is bounded and satisfies
\begin{equation}\label{eq:conclusion}
 f(X(t))\to0,\qquad \dot X(t)\to0,\qquad
 \omega(X)=[-1,1]\times\{0\},
\end{equation}
where 
$\omega(X)$ denotes the set of limits of $X(t_j)$ along sequences $t_j\to\infty$.
\end{theorem}
Theorem~\ref{thm:main}, together with the convergence results
in \cite{Attouch2018} and 
\cite{JangRyu2026},  completely resolves
the question of universal point convergence of Nesterov
flow for convex objectives with globally Lipschitz
gradients and nonempty compact minimizer sets.
In particular, $\alpha=3$ is the sharp damping threshold
even within this class of objectives.

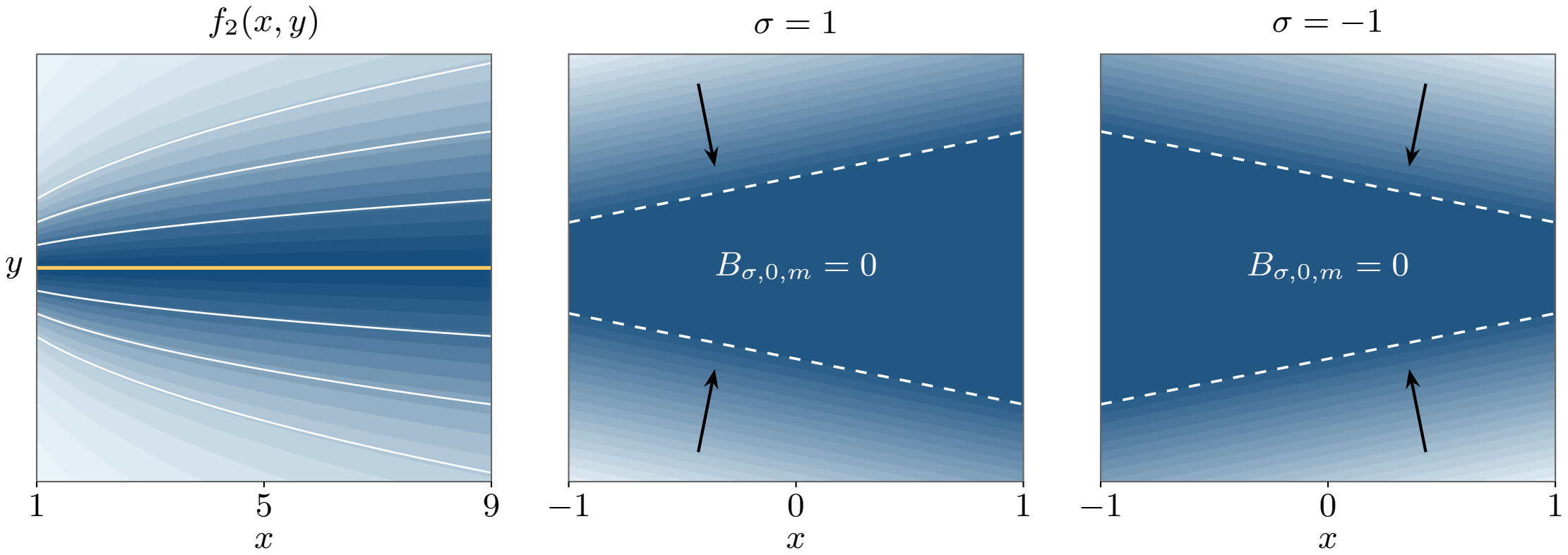
\begin{figure}[!t]
\centering
\begin{tikzpicture}[x=2.13cm,y=2.13cm,font=\footnotesize,
                    >={Stealth[length=1.8mm]}]

\providecommand{\WideValleyView}{1}

\definecolor{valley}{HTML}{174E7D}
\definecolor{mist}{HTML}{EDF6FA}
\definecolor{gold}{HTML}{FFCA61}

\ifnum\WideValleyView=1
  \def\twou{10+8*\x}
  \def\valleytitle{f_2(x,y)}
  \def\leftticks{-1/1,0/5,1/9}
  \def\contours{.005,.020,.045}
  \def\tones{.38/2,.25/4,.16/7,.11/11,.080/16,.060/22,
    .047/28,.038/34,.030/41,.023/49,.018/57,.014/65,
    .010/72,.007/79,.0045/85,.0025/91,.0012/96,.0004/100}
\else
  \def\twou{4+2*\x}
  \def\valleytitle{f_2(2+x,y)}
  \def\leftticks{-1/-1,0/0,1/1}
  \def\contours{.014,.06,.13}
  \def\tones{.38/3,.28/7,.215/12,.165/18,.13/25,.10/32,
    .08/40,.06/52,.048/60,.036/68,.026/76,.019/82,
    .014/87,.009/91,.005/95,.002/98,.0005/100}
\fi

\foreach \i/\direction in {0/1,1/1,2/-1}{
  \begin{scope}[shift={({2.34*\i},0)}]
    \begin{scope}
      \clip (-1,-.94) rectangle (1,.94);
      \fill[mist] (-1,-.94) rectangle (1,.94);

      \ifnum\i=0

        \foreach \h/\tone in \tones {
          \fill[valley!\tone!mist]
            plot[domain=-1:1,samples=33]
            (\x,{sqrt(\h*(\twou+\h))})
            -- plot[domain=1:-1,samples=33]
            (\x,{-sqrt(\h*(\twou+\h))})
            -- cycle;
        }

        \foreach \h in \contours {
          \foreach \sign in {-1,1}{
            \draw[white,line width=.5pt]
              plot[domain=-1:1,samples=33]
              (\x,{\sign*sqrt(\h*(\twou+\h))});
          }
        }

        \draw[gold,line width=1pt] (-1,0)--(1,0);

      \else

        \foreach \t in {18,17,...,0}{
          \pgfmathsetmacro{\level}{.042*\t}
          \pgfmathtruncatemacro{\shadelevel}{95-5*\t}
          \fill[valley!\shadelevel!mist]
            (-1,{.4-.2*\direction+\level})
            --(1,{.4+.2*\direction+\level})
            --(1,{-.4-.2*\direction-\level})
            --(-1,{-.4+.2*\direction-\level})
            --cycle;
        }

        \foreach \sign in {-1,1}{
           \draw[white,dashed,line width=.7pt]
            (-1,{\sign*(.4-.2*\direction)})
            -- (1,{\sign*(.4+.2*\direction)});

          \draw[->,black,line width=.8pt]
            ({-.43*\direction},{.81*\sign})
            -- ({-.357*\direction},{.445*\sign});
        }

        \node[white] at (0,0) {$B_{\sigma,0,m}=0$};

      \fi
    \end{scope}

    \draw[black!60,line width=.4pt]
      (-1,-.94) rectangle (1,.94);

    \ifnum\i=0
      \let\panelticks\leftticks
      \node at (0,1.08) {$\valleytitle$};
      \node[left] at (-1,0) {$y$};
    \else
      \def\panelticks{-1/-1,0/0,1/1}
      \node at (0,1.08) {$\sigma=\direction$};
    \fi

    \foreach \a/\ticklabel in \panelticks {
      \draw (\a,-.94)--++(0,-.025)
        node[below,inner sep=1.7pt] {$\ticklabel$};
    }

    \node at (0,-1.2) {$x$};

  \end{scope}
}
\end{tikzpicture}

\caption{Illustration of widening-valley potentials. The left
panel shows the objective function from \cite{Morteza2026}.
As we increase $x$, the shallow region becomes wider,
while the minimizers remain on the horizontal axis. The gold
line represents the minimizer ray. The middle and right panels
show the level sets of the smooth potential \eqref{eq:guide}
for $\sigma=1$ and $\sigma=-1$, respectively, with $c=0$ and
$m=1/5$. Darker colors
indicate smaller objective values, and the arrows indicate
the direction of the force on either side of the flat region.}
\label{fig:valley}
\end{figure}

\begin{theorem}\label{thm:escape}
For every $0<\alpha<3$, there exists a convex function $f\in C^\infty(\R^2)$ with
\[
 \min_{\R^2} f=0,\qquad \argmin f=[1,\infty)\times\{0\},\qquad
 \sup_{z\in\R^2}\|D^k f(z)\|<\infty\quad(k\ge1).
\]
The unique global regular solution $X=(x,y)$ of \eqref{eq:ode} with
$X_0=(2,1)$ satisfies
\begin{equation}\label{eq:escape}
 x(t)\to+\infty,\qquad y(t)\to0,\qquad
 f(X(t))\to0,\qquad \dot X(t)\to0 .
\end{equation}
\end{theorem}
We next explain the two key ideas behind our construction. The first is a class of convex potentials, which we refer to as
\emph{widening-valley potentials}, inspired by our earlier work
\cite{Morteza2026} (see Lemma \ref{lem:representation}). These potentials have the  property that
they can generate horizontal motion through vertical oscillations.
To see how this happens, think of a valley bounded by two slightly tilted
walls, as in the middle panel of Figure~\ref{fig:valley}. Above the flat region, the force points downward and to the right. Below the flat region, it points upward and to the right. Thus, as the trajectory moves from one wall to the other, the vertical component of the force changes sign while the horizontal component remains positive.

The key observation is that the magnitude of the horizontal component of the force is bounded above by the slope magnitude \(m\) of the walls. One may wonder
whether the trajectory can still travel a prescribed horizontal distance
before damping brings the motion to rest. Proposition~\ref{prop:guide} shows that, for $1<\alpha<3$,
we can generate arbitrarily large horizontal displacements
by choosing the slope sufficiently small. This is the key step inspired by \cite{Morteza2026}.

\begin{figure}
    \centering
    \resizebox{0.85\textwidth}{!}{
    \begin{tikzpicture}
\definecolor{navy}{HTML}{102C4A}
\definecolor{gold}{HTML}{FFD16D}
\definecolor{coral}{HTML}{E75436}

\def\Hval{0}
\expandafter\def\csname htab0\endcsname{0}
\pgfplotsinvokeforeach{1,...,180}{
  \edef\tval{\fpeval{(#1-0.5)/120}}
  \edef\zval{\fpeval{(3*\tval-1)/2}}
  \edef\blend{\fpeval{\zval>0 ? (\zval<1 ?
       1/(1+exp(1/\zval-1/(1-\zval))) : 1) : 0}}
  \edef\Hval{\fpeval{\Hval+((1-\blend)*exp(-1/\tval)+\blend)/120}}
  \ifnum\numexpr(#1/6)*6\relax=#1\relax
    \expandafter\edef\csname htab\the\numexpr#1/6\relax\endcsname{\Hval}
  \fi
}
\def\wallTable#1{\csname htab#1\endcsname}

\def\SQ{}\def\HS{}
\pgfplotsforeachungrouped \ii in {-31,...,30}{
  \edef\jj{\fpeval{\ii<0 ? -1-(\ii) : \ii}}
  \edef\yy{\fpeval{(\ii<0 ? -1 : 1)*(1+\jj/20)}}
  \def\negRow{}\def\posRow{}\def\escRow{}
  \pgfplotsforeachungrouped \kk in {0,...,30}{
    \edef\xx{\fpeval{1+\kk/20}}
    \edef\vval{\fpeval{round((\wallTable{\jj}+\wallTable{\kk})^(1/4),6)}}
    \edef\negRow{(-\xx,\yy,\vval)\negRow}
    \edef\posRow{\posRow(\xx,\yy,\vval)}
    \edef\escRow{(\fpeval{2-\xx},\yy,\vval)\escRow}
  }
  \edef\SQ{\SQ\negRow\posRow}
  \edef\HS{\HS\escRow(4.5,\yy,\fpeval{round(\wallTable{\jj}^(1/4),6)})}
}
\pgfplotsset{pzero/.style={
    view={0}{90},scale only axis,width=6.2cm,height=6.2cm,
    ymin=-2.5,ymax=2.5,zmin=0,zmax=1.2,
    ytick={-2,-1,0,1,2},
    xlabel={$x$},ylabel={$y$},ylabel style={rotate=-90},
    axis line style={navy!85,thin}, tick align=outside,tick pos=left,
    axis on top,clip=false,
    point meta min=0,point meta max=1.189207,
    colormap={valley}{
  rgb255=(23,78,125)
  rgb255=(237,246,250)},
    tick label style={font=\small},anchor=south west}},
\tikzset{rim/.style={draw=white,dashed,line width=.8pt},
        start/.style={circle,fill=coral,draw=white,line width=.85pt,
        inner sep=0pt,minimum size=6pt}}
\begin{axis}[pzero,at={(0,0)},xmin=-2.5,xmax=2.5,xtick={-2,-1,0,1,2},
   colorbar horizontal,
   colorbar style={at={(1.125,-.25)},anchor=north,
    width=10cm,height=.21cm,
    xtick={0,.177828,.316228,.562341,.840896,1,1.189207},
    xticklabels={$0$,$10^{-3}$,$10^{-2}$,$10^{-1}$,$0.5$,$1$,$2$},
    xticklabel style={font=\small},tick align=outside,
    ylabel={$P_0$},ylabel style={rotate=-90},
    ytick=\empty},
   title={$P_0(x,y)=W_1(x)+W_1(y)$}]
\addplot3[surf,shader=interp,mesh/cols=62] coordinates {\SQ};
\draw[rim] (axis cs:-1,-1) rectangle (axis cs:1,1);
\node[start] at (axis cs:0,.5) {};
\node[white] at (axis cs:0,.115) {$X_0=(0,\tfrac12)$};
\node[white] at (axis cs:0,-.53) {$K_0$};
\end{axis}
\begin{axis}[pzero,at={(7.75cm,0)},xmin=-.5,xmax=4.5,xtick={0,1,2,3,4},
  title={$P_0(x,y)=h_1(1-x)+W_1(y)$}]
\addplot3[surf,shader=interp,mesh/cols=32] coordinates {\HS};
\draw[rim,{Stealth[length=2mm]}-{Stealth[length=2mm]}]
  (axis cs:4.5,1)--(axis cs:1,1)--(axis cs:1,-1)--(axis cs:4.5,-1);
\node[start] at (axis cs:2,1) {};
\node[white] at (axis cs:2,.61) {$X_0=(2,1)$};
\node[white] at (axis cs:2.75,-.32) {$K_0$};
\end{axis}
\end{tikzpicture} 
}
\caption{Illustration of the initial potentials $P_0$ used
in the proofs of Theorem~\ref{thm:main} (left) and
Theorem~\ref{thm:escape} (right). In each panel, the dark blue
region represents the minimizer set $K_0$, and the red dot
indicates the initial position $X_0$.}
    \label{fig:P0}
\end{figure}
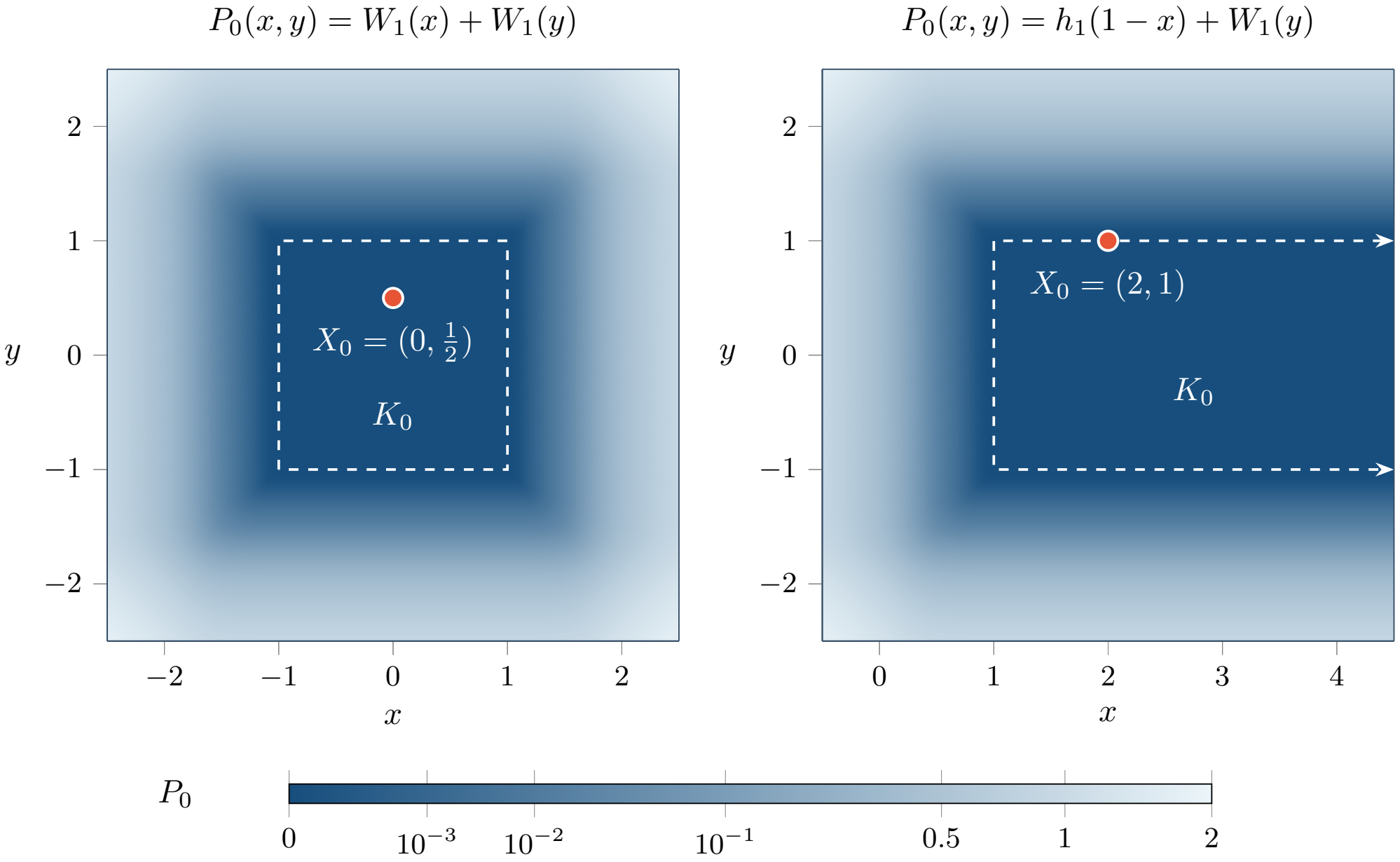

The second key idea is to start with a simple flat-bottomed potential
$P_0$ and successively perturb it using the widening-valley potentials
described above. Think of $P_0$ as a smooth convex potential whose
minimizer set is the square $[-1,1]^2$ (see Figure \ref{fig:P0}). If the initial position lies
in this square, then we get the trivial stationary trajectory. However, we perturb $P_0$ by adding a small multiple of one of these
widening-valley potentials to generate horizontal motion. Roughly speaking, the Nesterov trajectory for the perturbed potential
can be thought of as first following the trajectory associated with
the original potential and then, on a longer time scale,
approximately following the trajectory generated by the
perturbation alone, starting from rest at the point to which
the original trajectory converges. Lemma~\ref{lem:regular}
and Proposition~\ref{prop:restart} make these two statements precise.
The resulting trajectory can travel an additional large enough distance even when the perturbation is arbitrarily small. 

Finally, by repeating this procedure, at each step we choose the new
potential so that its minimizing rectangle lies inside the previous one.
The rectangles shrink to a line segment. For the limiting objective, we obtain a
trajectory that moves back and forth indefinitely between the two
ends of the segment. For Theorem~\ref{thm:escape}, we start with a half-strip
of minimizers and direct the motion to the right. The function for Theorem~\ref{thm:escape} is constructed similarly, the only difference being that only rightward motion needs to be generated (no back-and-forth mechanism is required).

We close the introduction by giving an outline of the paper.
In Section~\ref{sec:blocks}, we introduce the building blocks used in
both constructions. In Section~\ref{sec:estimates}, we show that at
every finite stage the trajectory converges.
In Sections~\ref{sec:drift} and~\ref{sec:restart}, we establish the two
properties of the perturbation described above. We first apply these
results to the escape problem and bounded trajectory problem in Section~\ref{sec:ray}. In Section \ref{sec:small-damping} we complete the proof for the case $\alpha\le 1$.

\section{Building Blocks}\label{sec:blocks}
In this section, we introduce the basic potentials used to
construct the objective functions in Theorems~\ref{thm:main}
and~\ref{thm:escape}. We fix
$1<\alpha<3$, and write $\lambda=\alpha-1$ and $r_+=\max\{r,0\}$.

\subsection{A Widening-Valley Potential}
We begin by explaining the connection between the potentials used here
and the ones in \cite{Morteza2026}. In that paper, the objective along
the trajectory is given by
\[
 f_p(x,y)=(x^p+|y|^p)^{1/p}-x,\qquad x>0,\qquad 1<p\le2.
\]
For every $m>0$, consider the following simpler hinge type function
\begin{equation}\label{eq:hinge}
 (|y|-mx)_+=(y-mx)_++(-y-mx)_+,\qquad x>0 .
\end{equation}
Its minimizers form a widening region $|y|\le mx$. In fact, the
potential $f_p$ is a weighted average of these flat-bottomed potentials.

\begin{lemma}\label{lem:representation}
For $x>0$ and $1<p\le2$, we have
\begin{equation}\label{eq:representation}
 f_p(x,y)=\int_0^\infty (|y|-mx)_+w_p(m)\,dm,
\end{equation}
where $w_p(m)=\,(p-1)m^{p-2}(1+m^p)^{1/p-2}$.
\end{lemma}
\begin{proof}
Set $\phi(r)=(1+r^p)^{1/p}-1$ for $r\ge0$. Then
$\phi(0)=\phi'(0)=0$ and
$$
 \phi''(r)=(p-1)r^{p-2}(1+r^p)^{1/p-2},\qquad r>0 .
$$
Since $\phi''$ is integrable near zero,
$\phi(r)=\int_0^r(r-m)\phi''(m)\,dm$. Taking $r=|y|/x$ and
multiplying by $x$ gives \eqref{eq:representation}. The weights integrate to
one since $\lim_{r\to\infty}\phi'(r)=1$.
\end{proof}

\subsection{The Wall Potential}
We now construct a smooth one-dimensional \emph{wall} and
use it together with its reflection to obtain a flat-bottomed
potential. Fix a smooth nondecreasing function
$\chi:\R\to[0,1]$ such that
\[
 \chi(s)=0\quad(s\le0),\qquad
 \chi(s)=\exp(-1/s)\quad(0<s\le1/3),\qquad
 \chi(s)=1\quad(s\ge1).
\]
For example, on $(0,\infty)$ take
$\chi(s)=(1-\theta(s))\exp(-1/s)+\theta(s)$, where $\theta$ is a
smooth nondecreasing cutoff equal to zero on $(-\infty,1/3]$ and
to one on $[1,\infty)$. For $\eta>0$ and $L\ge0$, set
\begin{equation}\label{eq:wall}
 h_\eta(r)=\int_0^{r_+}\chi(s/\eta)\,ds,\qquad
 W_L(r)=h_1(|r|-L).
\end{equation}
Notice that $W_L$ is a flat-bottomed potential with minimizer set
$[-L,L]$. In particular, $(x,y)\mapsto W_L(x)$ vanishes on the
vertical strip $[-L,L]\times\R$. The parameter \(\eta\) controls the width of the transition from slope zero to slope one. As \(\eta\downarrow0\), \(h_\eta\) converges uniformly to the positive-part function.

\begin{lemma}\label{lem:wall}
The functions $h_\eta$ and $W_L$ are nonnegative, convex, smooth
and $1$-Lipschitz, with bounded derivatives of every positive order.
For $r\ge0$, writing $D=h_\eta'(r)$, we have
\begin{equation}\label{eq:defect}
 0\le r-h_\eta(r)\le\eta,\qquad
 0\le rD-h_\eta(r)\le\eta D.
\end{equation}
Moreover,
\begin{equation}\label{eq:wallnear}
 h_1(r)\le r^2 h_1'(r)\qquad(0\le r\le1/3).
\end{equation}
\end{lemma}
\begin{proof}
We have $h_\eta'(r)=\chi(r/\eta)$ for every $r$. The properties of
$h_\eta$ follow immediately. Since $h_1$ is convex and nondecreasing,
$W_L$ is convex. Smoothness at the interfaces follows from the vanishing of all derivatives of $\chi$
at zero. To obtain \eqref{eq:defect}, write
\[
 r-h_\eta(r)=\int_0^r(1-h_\eta'(s))\,ds,\qquad
 rD-h_\eta(r)=\int_0^r(D-h_\eta'(s))\,ds .
\]
Both integrands vanish for $\eta\le s\le r$. They are nonnegative
and bounded above by $1$ and $D$, respectively. Finally,
$\chi(s)=s^2\chi'(s)$ on $(0,1/3]$, and hence
$h_1(r)=\int_0^r s^2\chi'(s)\,ds\le r^2\chi(r)$ on this interval.
\end{proof}
\subsection{A Smooth Widening-Valley Potential}
We next introduce three parameters that control the geometry of the widening-valley potential. The sign $\sigma\in\{-1,1\}$
controls the direction of horizontal motion, with $\sigma=1$
corresponding to motion to the right and $\sigma=-1$ to the left.
The parameter $c$ determines the vertical position of the valley,
while $m>0$ determines the slope of the walls. Write
$$
 u=2+\sigma x,\qquad v=y-c.
$$
Motivated by \eqref{eq:hinge}, we define the potential $B_{\sigma,c,m}$ on $\R^2$ by
\begin{equation}\label{eq:guide}
 B_{\sigma,c,m}(x,y)=h_{m^2}(v-mu)+h_{m^2}(-v-mu).
\end{equation}
The translation by $2$ ensures that $u\ge1$ on the square
$[-1,1]^2$. The reason for choosing
$m^2$ as the smoothing parameter will become clear in the proof of
Proposition~\ref{prop:guide}.

\begin{lemma}\label{lem:layer}
For fixed $\sigma,c,m$, the function $B=B_{\sigma,c,m}$ is smooth,
nonnegative and convex, with bounded derivatives of every positive
order. The zero set of $B=B_{\sigma,c,m}$ is $|v|\le mu$, and $-\sigma B_x\ge0$ everywhere.
For $u>0$, putting $r=(|v|-mu)_+$ and $D=h_{m^2}'(r)$, we have
\begin{equation}\label{eq:force}
 B=h_{m^2}(r),\qquad -\nabla B=(\sigma mD,-\sgn(v)D).
\end{equation}
\end{lemma}
\begin{proof}
Both terms in \eqref{eq:guide} are compositions of $h_{m^2}$ with
affine functions. They vanish simultaneously precisely when
$v\le mu$ and $-v\le mu$. Differentiation gives
$$
 -\sigma B_x=m\bigl(h_{m^2}'(v-mu)+h_{m^2}'(-v-mu)\bigr)\ge0 .
$$
When $u>0$, at most one of the two terms is active, which gives
\eqref{eq:force}. 
\end{proof}

We multiply $B_{\sigma,c,m}$ by a positive number $a$ to have small perturbation. We will first choose $m$ and then take
$a$ as small as needed.
\subsection{Overview of Construction with Building Blocks}
We next explain the potentials obtained at each finite
stage. For the bounded example we start with
\begin{equation}\label{eq:square}
 P_0(x,y)=W_1(x)+W_1(y),\qquad K_0=[-1,1]^2,\qquad X_0=(0,1/2).
\end{equation}
For the escape example we remove the wall on the right and start with
\begin{equation}\label{eq:halfstrip}
 P_0(x,y)=h_1(1-x)+W_1(y),\qquad K_0=[1,\infty)\times[-1,1],
 \qquad X_0=(2,1).
\end{equation}
In either case $K_0=\argmin P_0$ and the trajectory is stationary.
We will successively perturb $P_0$ by setting
\begin{equation}\label{eq:finite}
 P_n=P_{n-1}+a_n B_{\sigma_n,c_n,m_n}
             +\gamma_n W_{r_n}(y-c_n)+b_n W_{L_n}(x).
\end{equation}
Here $a_n,\gamma_n>0$, $I_0=[-1,1]$ and
\begin{equation}\label{eq:intervals}
 I_n=[c_n-r_n,c_n+r_n]\subset\intr I_{n-1},\qquad 0<r_n<m_n .
\end{equation}
For \eqref{eq:square} we take $\sigma_n=(-1)^{n+1}$,
$b_n>0$ and $0<L_n<L_{n-1}$, with $L_0=1$. For \eqref{eq:halfstrip}
we take $\sigma_n=1$ and omit the last term in \eqref{eq:finite}.

The roles of the three terms in \eqref{eq:finite} are different.
The first generates horizontal motion. The second restricts the
vertical coordinate of the minimizers to $I_n$. The last term
allows us to prescribe the length of the limiting segment after
normalizing the initial position. More precisely,
\begin{equation}\label{eq:rectangles}
 K_n:=\argmin P_n=\{P_n=0\}=
 \begin{cases}
 [-L_n,L_n]\times I_n&\text{in the bounded example},\\
 [1,\infty)\times I_n&\text{in the escape example}.
 \end{cases}
\end{equation}
Suppose that $K_{n-1}$ has the asserted form. Since all
the summands in \eqref{eq:finite} are nonnegative, every zero
of $P_n$ must belong to $K_{n-1}$. The new coordinate wall
$W_{r_n}(y-c_n)$ restricts the vertical coordinate to $I_n$.
In the bounded example, the additional wall $W_{L_n}(x)$ also
restricts the horizontal coordinate to $[-L_n,L_n]$. Thus, the
common zero set of $P_{n-1}$ and the new coordinate walls is
precisely the set indicated in \eqref{eq:rectangles}.

It remains to verify that the tilted walls do not shrink this
set any further. In the bounded example, we have $|x|\le L_n<1$,
and hence $2+\sigma_n x\ge 2-|x|>1$. In the escape example,
we have $\sigma_n=1$ and $x\ge1$, so that $2+\sigma_n x\ge3$.
Therefore, in either case, by \eqref{eq:intervals},
\[
 |y-c_n|\le r_n<m_n\le m_n(2+\sigma_n x).
\]
By Lemma~\ref{lem:layer}, both tilted walls vanish throughout
this set. This proves \eqref{eq:rectangles} by induction.

\section{Convergence of Finite-Stage Dynamics}\label{sec:estimates}

\subsection{Finite-Time Stability and Energy Dissipation}
The following lemma shows that a small uniform perturbation of
the gradient of a potential $P$ leads to a small change in the
associated trajectory in the $C^1$ norm on any fixed finite time
interval.

\begin{lemma}\label{lem:regular}
Suppose $\alpha>0$ and $\nabla P$ is globally Lipschitz. For each
initial position, \eqref{eq:ode} with $f=P$ has a unique global regular
solution $X_P$. If $\nabla P_j$ are globally Lipschitz and
$\|\nabla P_j-\nabla P\|_\infty\to0$, then $X_{P_j}\to X_P$ in
$C^1$ on every compact time interval for the same initial data.
\end{lemma}

\begin{proof}
Existence and uniqueness of a regular solution follow
by the same argument as in
\cite[Lemma~3.3]{Morteza2026} (see also \cite{SuBoydCandes2016,MortezaWright2026}).

Every regular solution satisfies
\begin{equation}\label{eq:momentum}
 X'(t)=-t^{-\alpha}\int_0^t
 s^\alpha\nabla P(X(s))\,ds.
\end{equation}
Set $L=\operatorname{Lip}(\nabla P)$,
$\eta_j=\|\nabla P_j-\nabla P\|_\infty$, and
\[
 D_j(t)=\sup_{0\leq s\leq t}
 \|X_{P_j}(s)-X_P(s)\|.
\]
The integral representation gives
\[
 \|X_{P_j}'(t)-X_P'(t)\|
 \leq\frac{t}{\alpha+1}
 \bigl(\eta_j+LD_j(t)\bigr).
\]
Integration and Gronwall's inequality yield
\[
 D_j(T)\leq
 \frac{\eta_jT^2}{2(\alpha+1)}
 \exp\left(\frac{LT^2}{2(\alpha+1)}\right).
\]
The estimate for the velocities now gives the desired convergence in $C^1$.
\end{proof}
We next recall the following standard lemma which shows that the total mechanical energy is nonincreasing along every Nesterov trajectory.

\begin{lemma}\label{lem:energy}
Let $P\ge0$ be a $C^{1}$ and convex function with minimum zero. Let $X$ be a regular trajectory for $P$ with $\alpha>0$.
$H_P(t)=\|X'(t)\|^2/2+P(X(t))$ satisfies
\begin{equation}\label{eq:energy}
 H_P'=-\frac{\alpha}{t}\|X'\|^2,\qquad
 (t^2H_P)'=2tP(X)-(\alpha-1)t\|X'\|^2,\qquad H_P(t)\to0.
\end{equation}
Moreover, when $P$ is coercive, the trajectory is bounded.
\end{lemma}
\begin{proof}
The first identity follows by taking the inner product of
both sides of the ODE with $X'$, and the second by the product rule.
Convergence of the objective values also follows from
the rate estimates in \cite[Theorem~2.1]{AttouchChbaniRiahi2019}. Fix $z\in\argmin P$ and put $D(t)=\|X(t)-z\|^2/2$.
By the first identity, $X'$ is bounded and
$\int_1^\infty \|X'\|^2/t\,dt<\infty$ and therefore $D'(t)=O(t)$.
By convexity, $D''+\alpha D'/t\le\|X'\|^2-P(X)$ and dividing by $t$
and integrating by parts, we obtain
$$
 \int_1^T\frac{P(X)}t dt
 \le\int_1^T\frac{\|X'\|^2}t dt
 -\left[\frac{D'}t+(\alpha+1)\frac D{t^2}\right]_1^T
 -2(\alpha+1)\int_1^T\frac D{t^3}\,dt .
$$
Since $D\ge0$ and $D'(T)/T$ is bounded, the right hand side is
bounded above independently of $T$. Thus $\int_1^\infty H_P/t\,dt<\infty$. Therefore $H_P(t)\to0$. Finally, since $P(X(t))\le H_P(t)\le H_P(0)$,
therefore the trajectory remains in the sublevel set
$\{P\le H_P(0)\}$, which is compact when $P$ is coercive.
\end{proof}

\subsection{Minimizer Sets with Nonempty Interior}
Here we use a Lyapunov function of the
form considered in \cite{Attouch2018,AttouchChbaniRiahi2019}.
Recall that $\lambda=\alpha-1$ and fix $0<\mu<\lambda$.
Along a curve $X$ we define
\begin{equation}\label{eq:L}
 \E_z[P,X](t)=t^2P(X)+\frac12\|tX'+\mu(X-z)\|^2
                 +\frac{\mu(\lambda-\mu)}2\|X-z\|^2 .
\end{equation}
For $P\ge0$ the triangle inequality gives
\begin{equation}\label{eq:Lcoercive}
 \|X-z\|+t\|X'\|+t\sqrt{P(X)}\le C_0\sqrt{\E_z[P,X](t)}
\end{equation}
with $C_0$ depending only on $\alpha,\mu$. If $X$ solves the
equation for $P+aQ$, differentiating \eqref{eq:L} with $P$ alone
in its first term gives
\begin{align}
 \E_z'={}&t\bigl(2P(X)-\mu\ip{\nabla P(X)}{X-z}
                  -(\lambda-\mu)\|X'\|^2\bigr)\notag\\
          &-at\ip{tX'+\mu(X-z)}{\nabla Q(X)} .
 \label{eq:Lprime}
\end{align}
We first use this identity with $a=0$ and later with $a>0$.

\begin{proposition}\label{prop:interior}
Suppose $P$ is a nonnegative $C^1$ convex function and
$K=\{P=0\}$ has nonempty interior and assume $\alpha>1$. Then every bounded
global regular trajectory for $P$ has finite length, converges to
some $q\in K$ and satisfies
\begin{equation}\label{eq:rest}
 \int_1^\infty t\bigl(\|\nabla P(X(t))\|+H_P(t)\bigr)\,dt<\infty,
 \qquad t^2H_P(t)\to0,\qquad tX'(t)\to0 .
\end{equation}
\end{proposition}

\begin{proof}
For $z\in\intr K$, choose $d_z>0$ with $\overline B(z,d_z)\subset K$.
By convexity we have,
\begin{equation}\label{eq:ball}
 \ip{\nabla P(w)}{w-z}\ge P(w)+d_z\|\nabla P(w)\|,
 \qquad P(w)\le\dist(w,K)\|\nabla P(w)\|.
\end{equation}
By Lemma~\ref{lem:energy} and compactness, $\dist(X(t),K)\to0$.
Whenever $\dist(w,K)\le\mu d_z/4$, above inequalities imply
\begin{equation}\label{eq:absorb}
 2P(w)-\mu\ip{\nabla P(w)}{w-z}
 \le-\tfrac12\mu d_z\|\nabla P(w)\| .
\end{equation}
Choose $T\ge1$ sufficiently large that
$\dist(X(t),K)\le\mu d_z/4$ for all $t\ge T$.
Combining the preceding inequality with
\eqref{eq:Lprime} for $a=0$, we obtain
\[
 \mathcal E_z'(t)
 \le -\frac{\mu d_z}{2}t\|\nabla P(X)\|
      -(\lambda-\mu)t\|X'\|^2,\qquad t\ge T.
\]
Since $\mathcal E_z$ is nonnegative and $0<\mu<\lambda$,
integration gives
\[
 \int_T^\infty t\|\nabla P(X)\|\,dt<\infty,
 \qquad
 \int_T^\infty t\|X'\|^2\,dt<\infty.
\]
Moreover, by the second inequality in \eqref{eq:ball},
\[
 P(X(t))\le \frac{\mu d_z}{4}\|\nabla P(X(t))\|,
 \qquad t\ge T.
\]
Thus $\int_T^\infty tP(X(t))\,dt<\infty$, which says $tH_P(t)$ is integrable. Monotonicity gives
$(3/8)t^2H_P(t)\le\int_{t/2}^t rH_P(r)\,dr\to0$. Finally, \eqref{eq:momentum} and Tonelli's
theorem give
\[
 \int_0^\infty\|X'(t)\|\,dt
 \le\int_0^\infty s^\alpha\|\nabla P(X(s))\|
              \int_s^\infty t^{-\alpha}\,dt\,ds
 =\frac1{\alpha-1}\int_0^\infty s\|\nabla P(X(s))\|\,ds<\infty .
\]
Thus $X(t)$ converges to a point $q$, and $P(q)=0$ by
Lemma~\ref{lem:energy}.
\end{proof}

\begin{corollary}\label{cor:finite}
For every $n\ge0$, the trajectory for $P_n$ in either
\eqref{eq:square} or \eqref{eq:halfstrip}, with the updates
\eqref{eq:finite}, converges to a point of $K_n$, has finite
length and satisfies \eqref{eq:rest}.
\end{corollary}
\begin{proof}
In the bounded example $P_n\ge W_1(x)+W_1(y)$ is coercive.
For the escape example $P_n\ge W_1(y)$, so $y(t)$ is bounded.
Moreover, $\partial_x P_n\le0$ everywhere, and hence
$x'(t)\ge0$ by \eqref{eq:momentum}. If $x$ were unbounded,
then $x(t)\to\infty$. For every $1\le i\le n$ we would
eventually have $|y(t)-c_i|<m_i(2+x(t))$. As there are only
finitely many pairs of walls, all horizontal forces would vanish
after some finite time. We would then have $x'(t)=Ct^{-\alpha}$
on this tail, contradicting $x(t)\to\infty$ since $\alpha>1$.
The conclusion now follows from Proposition~\ref{prop:interior}
and \eqref{eq:rectangles}.
\end{proof}

\section{Horizontal Motion in a Widening Valley}
\label{sec:drift}
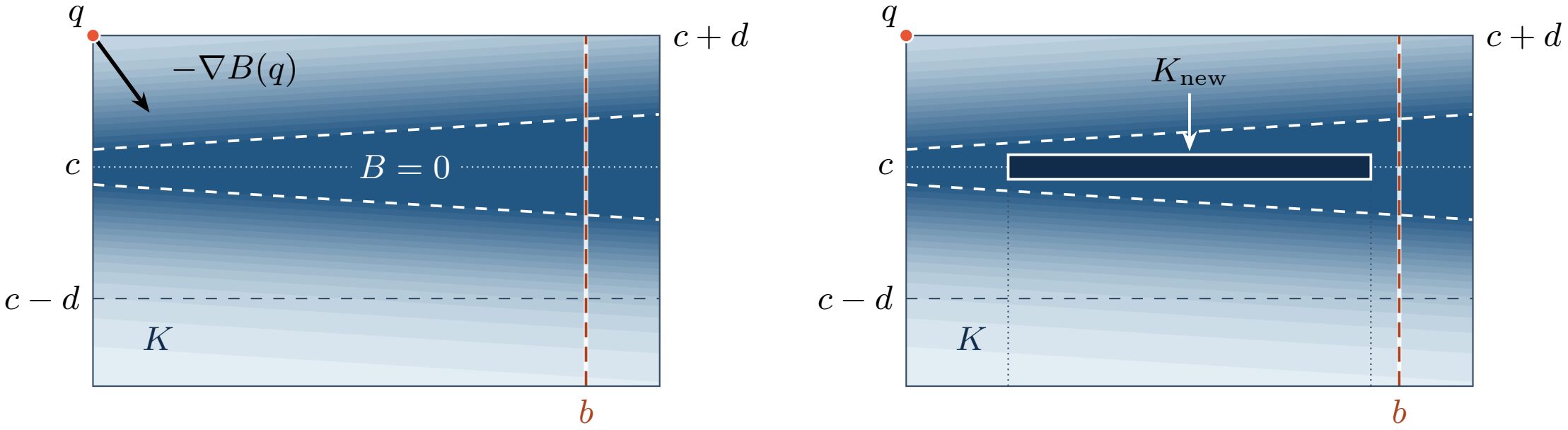
\begin{figure}[!t]
\centering

\begin{tikzpicture}[x=2.65cm,y=1.64cm,>={Stealth[length=1.9mm]},
                    font=\footnotesize]
\definecolor{valley}{HTML}{174E7D}
\definecolor{mist}{HTML}{EDF6FA}
\definecolor{rust}{HTML}{AA421E}
\definecolor{coral}{HTML}{E75436}
\definecolor{navy}{HTML}{102C4A}

\foreach \j in {0,1}{
  \begin{scope}[shift={({2.87*\j},0)}]
    \begin{scope}
      \clip (-1,-1) rectangle (1,1);
      \fill[mist] (-1,-1) rectangle (1,1);
      \foreach \t in {18,17,...,0}{
        \pgfmathsetmacro{\level}{.035*\t+.52*(\t/18)^8}
        \pgfmathtruncatemacro{\tone}{95-5*\t}
        \fill[valley!\tone!mist]
          (-1,{.15-\level}) -- (1,{-.05-\level})
          -- (1,{.55+\level}) -- (-1,{.35+\level}) -- cycle;
      }
      \draw[white,dashed,line width=.7pt]
        (-1,.15)--(1,-.05) (-1,.35)--(1,.55);
      \draw[white!80!valley,densely dotted] (-1,.25)--(1,.25);
      \draw[navy!85,dashed] (-1,-.5)--(1,-.5);
      \draw[rust,dash pattern=on 4pt off 2.5pt,line width=.7pt,
        preaction={draw=white,opacity=.85,line width=1.15pt}] (.74,-1)--(.74,1);
    \end{scope}
    \draw[navy!85] (-1,-1) rectangle (1,1);
    \node[below,rust] at (.74,-1) {$b$};
    \node[left] at (-1,.25) {$c$};
    \node[left] at (-1,-.5) {$c-d$};
    \node[right] at (1,1) {$c+d$};
    \node[navy] at (-.77,-.73) {$K$};

    \ifnum\j=0
      \draw[->,line width=1.05pt,black] (-1,1)--(-.80,.56);
      \node[black] at (-.5,.805) {$-\nabla B(q)$};
      \node[white,fill=valley!95!mist,inner sep=2pt] at (.10,.25) {$B=0$};
    \else
      \draw[navy!85,densely dotted]
        (-.64,.18)--(-.64,-1) (.64,.18)--(.64,-1);
      \filldraw[fill=navy,draw=white,line width=.7pt]
        (-.64,.18) rectangle (.64,.32);
      \node[black] at (0,.795) {$K_{\rm new}$};
      \draw[->,white,line width=.72pt] (0,.67)--(0,.34);
    \fi
    \filldraw[fill=coral,draw=white,line width=.55pt] (-1,1) circle (1.8pt);
    \node[above left,inner sep=2pt] at (-1,1) {$q$};
  \end{scope}
}
\end{tikzpicture}
\caption{Geometry of one perturbation with $\sigma=1$ and $q$ at
the upper left corner of $K$. In the left panel the force at $q$
points into the rectangle. Its angle is exaggerated for visibility.
The comparison trajectory stays between $c-d$ and $c+d$ until it
crosses the dashed vertical line. The shaded wedge is the zero set
of $B$ inside $K$. In the right panel the two coordinate walls
restrict the new minimizer set to the smaller dark rectangle.}
\label{fig:rectangle}
\end{figure}

Suppose that the trajectory for a finite-stage potential $P$ converges
to $q=(q_x,q_y) \in K$ and write $K=\argmin P=J\times I$, where
$J=[-L,L]$ or $J=[1,\infty)$. We would like to generate additional
horizontal motion starting at $q$. In this section we run the Nesterov
flow for $B_{\sigma,c,m}$ alone, starting from rest at $q$. In the next
section we return to the original initial position and perturb $P$. For $J=[-L,L]$ we take $\sigma\in\{-1,1\}$ and a threshold $b$
such that $\sigma q_x<b<L$. For $J=[1,\infty)$ we take $\sigma=1$
and any $b>q_x$. We choose $c$ so that
\begin{equation}\label{eq:center}
 d=|q_y-c|>0,\qquad [c-d,c+d]\subset I,\qquad 2c-q_y\in\intr I .
\end{equation}
The first condition says that $q$ lies off the center line
$y=c$, so that the new potential generates motion for all
sufficiently small slopes $m>0$. The second condition says
that the strip $|y-c|\leq d$ lies within the vertical bounds
of $K$. Finally, the third condition says that the reflection
of $q_y$ about $c$ lies strictly inside $I$. Figure~\ref{fig:rectangle} illustrates
the case where $q$ is a corner of the rectangle. 

The following proposition shows that, by choosing the slope of
the widening valley sufficiently small, we can generate as much
horizontal motion as we wish within $K$, while keeping the
trajectory in the interior of $K$.

\begin{proposition}\label{prop:guide}
Let $1<\alpha<3$, $K=J\times I$, and $q=(q_x,q_y)\in K$.
If $J=[-L,L]$ with $0<L\leq1$, take $\sigma\in\{-1,1\}$ and
$\sigma q_x<b<L$. If $J=[1,\infty)$, take $\sigma=1$ and $b>q_x$.
Choose $c$ as in \eqref{eq:center} and put $d=|q_y-c|$.
For all sufficiently small $m>0$, the regular trajectory $(x,y)$
for $B_{\sigma,c,m}$ starting from rest at $q$ satisfies, for some
$s_*>0$,
\begin{equation}\label{eq:excursion}
 \sigma x(s_*)>b,\qquad
 (x(s),y(s))\in\intr K,\quad |y(s)-c|<d
 \qquad(0<s\leq s_*).
\end{equation}
\end{proposition}

\begin{proof}
Write $B=B_{\sigma,c,m}$ and $\lambda=\alpha-1>0$.
For each fixed $m>0$, by Lemma~\ref{lem:layer}, the gradient of $B$ is globally Lipschitz. Thus by Lemma~\ref{lem:regular} the trajectory exists for all $s\geq0$. Set
\[
 u=2+\sigma x,\qquad v=y-c,\qquad Z=(u,v),\qquad
 u_0=2+\sigma q_x,\qquad u_*=2+b.
\]
We have $1\leq u_0<u_*$. Since $-\sigma B_x\geq0$ everywhere,
\eqref{eq:momentum} gives
\[
 u'(s)=\frac{1}{s^\alpha}\int_0^s
 t^\alpha\bigl(-\sigma B_x(x(t),y(t))\bigr)\,dt\geq0
 \qquad(s>0).
\]
Thus $u(s)\geq u_0>0$ for all $s\geq0$. Next, write
\[
 r(s)=(|v(s)|-mu(s))_+,\qquad
 U(s)=h_{m^2}(r(s)),\qquad D(s)=h_{m^2}'(r(s)).
\]
By \eqref{eq:force}, we have
\begin{equation}\label{eq:free}
 u''+\frac{\alpha}{s}u'=mD,\qquad
 v''+\frac{\alpha}{s}v'=-\sgn(v)D,\qquad
 E=\frac12\|Z'\|^2+U.
\end{equation}
We first show that $|v|<d$ up to the first contact with $u=u_*$.
We then show that this contact occurs in finite time.

\smallskip
\noindent\textbf{Controlling the vertical oscillations.}
Choose $m>0$ sufficiently small that
\begin{equation}\label{eq:slope}
 mu_*+m^2<\frac d2,\qquad
 m(u_*-u_0)<\frac{\alpha d}{2(\alpha+1)}.
\end{equation}
Since $u_0<u_*$, we have $r(0)=d-mu_0>d/2+m^2$, therefore $D(0)=1$.
Thus $D$ is positive for all sufficiently small positive times.
Since $D\geq0$ everywhere, integrating the first equation in
\eqref{eq:free} gives
\[
 u'(s)=\frac{m}{s^\alpha}\int_0^s t^\alpha D(t)\,dt>0
 \qquad(s>0).
\]

Set $\tau=\sqrt{(\alpha+1)d}$. Up to time $\tau$ or the first
contact with $u=u_*$, the second equation
in \eqref{eq:free} and $0\leq D\leq1$ give
$$
 |v'(s)|\leq\frac{s}{\alpha+1},\qquad
 |v(s)-v(0)|\leq\frac{s^2}{2(\alpha+1)}\leq\frac d2.
$$
Hence $v$ does not change sign and
$|v|\geq d/2>mu_*+m^2$ and it follows that $D=1$ on this interval. Therefore, $v'(s)=-\sgn(v(0))s/(\alpha+1)$ and $|v|$ decreases strictly. If by time $\tau$, $u\le u_{\ast}$, then the
dissipation identity in \eqref{eq:energy} gives
$$
 E(0)-E(\tau)
 \geq \alpha\int_0^\tau\frac{s}{(\alpha+1)^2}\,ds
 =\frac{\alpha d}{2(\alpha+1)}.
$$
At any later return to $|v(s)|=d$ with $u(s)\leq u_*$, the
$1$-Lipschitz property of $h_{m^2}$ and \eqref{eq:slope} would give
$$
 U(s)=h_{m^2}(d-mu(s))
 \geq E(0)-m(u_*-u_0)>E(\tau),
$$
contradicting $U(s)\leq E(s)\leq E(\tau)$. Thus $|v(s)|<d$
at all positive times up to the first contact
with $u=u_*$, or for all positive times.

\smallskip
\noindent\textbf{Reaching the horizontal threshold.}
Suppose that there is a sequence
$m\downarrow0$ for which $u(s)\leq u_*$ for every $s\geq0$. We may assume that $m\leq1$ and
\eqref{eq:slope} holds.  By previous step, $|v|\leq d$. Multiplying the first equation in \eqref{eq:free} by $s$ and
integrating, we obtain
\[
 M(S):=m\int_0^S sD(s)\,ds
 =Su'(S)+\lambda\bigl(u(S)-u_0\bigr).
\]
Since $u$ is increasing and bounded, it has a finite limit $u_\infty$.
As in \cite[Lemma~3.6]{Morteza2026}, Tonelli's theorem gives
\[
 u_\infty-u_0
 =m\int_0^\infty t^\alpha D(t)
       \left(\int_t^\infty s^{-\alpha}\,ds\right)dt
 =\frac{M(\infty)}{\lambda}.
\]
Thus, using $0\leq D\leq1$ and $0\leq su'(s)\leq M(s)$, we have
\[
 M(S)\leq\min\left\{\frac{mS^2}{2},\lambda(u_*-u_0)\right\},
 \qquad
 \int_0^S su'(s)^2\,ds\leq M(S)(u_*-u_0).
\]

We now use the energy from \cite[Equation~(4.6)]{Morteza2026},
\[
 H(s)=s^2U+\frac12s^2u'^2+\frac12(sv'+\lambda v)^2.
\]
By \eqref{eq:free}, $(sv'+\lambda v)'=-s\sgn(v)D$.
Also, $U'=D(\sgn(v)v'-mu')$ and $|v|D=rD+muD$. Differentiating $H$ gives
\begin{align*}
 H'&=2sU-\lambda s\bigl(u'^2+|v|D\bigr)\\
   &=(3-\alpha)sU
       -\lambda s\bigl(u'^2+muD+(rD-U)\bigr).
\end{align*}
Since $0\leq rD-U\leq m^2D$ by \eqref{eq:defect}, we obtain
\[
 \int_0^S s\bigl(u'^2+muD+(rD-U)\bigr)\,ds
 \leq\bigl((u_*-u_0)+u_*+m\bigr)M(S).
\]
Moreover, \eqref{eq:defect} gives $|v|\leq r+mu_*\leq U+m^2+mu_*$.
Hence $v^2\leq d|v|\leq C(U+m)$, and
$H(S)\leq C(S^2E(S)+m)$ for $S\geq1$.
Since $m\leq\min\{mS^2,1\}$ for $S\geq1$, integrating above identity and using $H(0)=\lambda^2d^2/2$ and the bound on $M(S)$
we get
\begin{equation}\label{eq:horizontal-estimate}
 \frac{\lambda^2d^2}{2}+(3-\alpha)\int_0^S sU(s)\,ds
 \leq C\bigl(S^2E(S)+\min\{mS^2,1\}\bigr)
 \qquad(S\geq1).
\end{equation}

We next prove integrability for each fixed $m$ in the sequence.
Since $0\leq U\leq rD\leq dD$, we have
\[
 \int_0^\infty sU(s)\,ds\leq\frac{d}{m}M(\infty)<\infty.
\]
Integrating $(s^2E)'=2sU-\lambda s\|Z'\|^2$ from
\eqref{eq:energy} gives
\[
 \int_0^S sE(s)\,ds
 =\left(1+\frac1\lambda\right)\int_0^S sU(s)\,ds
    -\frac{S^2E(S)}{2\lambda}.
\]
In particular, $\int_0^\infty sE(s)\,ds<\infty$. Since $E$ is
nonincreasing,
\[
 \frac38 S^2E(S)\leq\int_{S/2}^S sE(s)\,ds\longrightarrow0.
\]
We may now let $S\to\infty$ in \eqref{eq:horizontal-estimate}
for each fixed $m$. This yields
\[
 \frac{\lambda^2d^2}{2}+(3-\alpha)\int_0^\infty sU(s)\,ds\leq C.
\]
Since $3-\alpha>0$, the energy identity gives the
uniform bound
\begin{equation}\label{eq:uniform}
 \int_0^\infty sE(s)\,ds\leq C.
\end{equation}

On the other hand, since $(3-\alpha)\int_0^S sU(s)\,ds$ is non-negative in \eqref{eq:horizontal-estimate}, it follows that
\[
 \frac{\lambda^2d^2}{4}\log(1/m)
 \leq C\int_1^{m^{-1/2}}\bigl(SE(S)+mS\bigr)\,dS\leq C,
\]
where we used \eqref{eq:uniform} and
$\int_1^{m^{-1/2}}mS\,dS=(1-m)/2$.
Now the left-hand side diverges as $m\downarrow0$ which is
a contradiction. Thus, for every sufficiently small $m>0$, there is a first time
$s_b>0$ at which $u(s_b)=u_*$. For $0<s\leq s_b$, we have
$\sigma q_x<\sigma x(s)\leq b$ and $|y(s)-c|<d$.
The choice of $b$ and \eqref{eq:center} therefore give
$(x(s),y(s))\in\intr K$ throughout this interval. Since
$u'(s_b)>0$ and the inequality is strict at $s_b$,
we may choose $s_*>s_b$ sufficiently close to $s_b$ to obtain
\eqref{eq:excursion}.
\end{proof}
\section{Generating a New Horizontal Motion by a Small Perturbation}\label{sec:restart}
The following proposition shows that, by perturbing
the current finite-stage potential, we can recover the
widening-valley motion on a longer time scale while keeping
the initial position $X_0$ fixed.
\begin{proposition}\label{prop:restart}
Let $P$ be any finite-stage potential, in either construction of Section~\ref{sec:blocks}. Let $K=\argmin P$,
$q=\lim_{t\to\infty}X_P(t)$, and choose $\sigma,b,c$ as in
Section~\ref{sec:drift}. Fix $m>0$ sufficiently small for
Proposition~\ref{prop:guide} and \eqref{eq:slope}, and write
$B=B_{\sigma,c,m}$. Denote by $Z_B$ the regular trajectory for
$B$ starting from rest at $q$, and let $s_*$ be as in
\eqref{eq:excursion}. If $X_a$ is the regular trajectory for
$P+aB$ starting from rest at the original point $X_0$, then
\begin{equation}\label{eq:twoscales}
 \begin{aligned}
 X_a(t)&\longrightarrow X_P(t)&&\text{in } C^1([0,T])\quad\text{for every }T>0,\\
 Z_a(s):=X_a(s/\sqrt a)&\longrightarrow Z_B(s)&&\text{in } C^1([r,s_*])\quad\text{for every }0<r<s_*,
 \end{aligned}
 \qquad a\downarrow0 .
\end{equation}
In particular, for every $T_0>0$ and all sufficiently small $a>0$,
\begin{equation}\label{eq:late}
 \sigma x_a(t)>b\qquad\text{at }t=s_*/\sqrt a\ge T_0 .
\end{equation}
\end{proposition}
\begin{proof}
The first assertion follows from Lemma~\ref{lem:regular}, since
$\|\nabla B\|_\infty<\infty$. For the second, set $s=\sqrt a\,t$
and recall that $Z_a(s)=X_a(s/\sqrt a)$. The chain rule gives
\begin{equation}\label{eq:rescaling}
 Z_a''+\frac{\alpha}{s}Z_a'
 =-\nabla B(Z_a)-\frac1a\nabla P(Z_a).
\end{equation}
By \eqref{eq:slope}, $|q_y-c|-m(2+\sigma q_x)>m^2$.
Therefore, by \eqref{eq:force}, $-\nabla B$ is constant on
a ball about $q$. Denote this constant vector by $F$.
All previously added widening-valley potentials
$B_{\sigma_i,c_i,m_i}$ vanish in a neighborhood of $q$,
since
\[
 |q_y-c_i|\leq r_i<m_i(2+\sigma_i q_x)
\]
for every earlier index $i$. The only coordinate walls that can be active
near $q$ are those corresponding to the faces of $K$ containing
$q$. In the escape construction the wall at $x=1$ is inactive
near $q$ since $q_x\geq2$. Let $N(q)$ be the set of inward unit normals to these faces.
Locally we have
\[
 P(w)=\sum_{e\in N(q)}\beta_e h_1(-\langle w-q,e\rangle),
 \qquad \beta_e>0.
\]
Put $\lambda=\alpha-1$ and fix $0<\mu<\lambda$.
Since $h_1(\zeta)\leq\zeta^2 h_1'(\zeta)$ for $0\leq\zeta\leq1/3$,
we have $2h_1(\zeta)\leq\mu\zeta h_1'(\zeta)$ for $\zeta$ near zero.
Also, $\langle z-q,e\rangle\geq0$ for every $z\in K$ and $e\in N(q)$.
Next, we may choose $R>0$
so that, for $\|w-q\|<R$,
\begin{equation}\label{eq:restart-local-signs}
 \begin{aligned}
 -\nabla B(w)&=F,\\
 2P(w)&\leq\mu\langle\nabla P(w),w-q\rangle,\\
 \langle\nabla P(w),z-q\rangle&\leq0\qquad(z\in K).
 \end{aligned}
\end{equation}

Next, choose $0<S_0<s_*$ 
sufficiently small that
\[
 \|Z_B(s)-q\|<R/3
 \qquad(0\leq s\leq S_0).
\]
Since $\nabla B$ is constant in this neighborhood,
the trajectory $Z_B$ satisfies
\[
 Z_B''+\frac{\alpha}{s}Z_B'=F,\qquad
 Z_B(0)=q,\qquad Z_B'(0)=0.
\]
Multiplying by $s^\alpha$ and integrating twice, we obtain
\[
 Z_B'(s)=\frac{s}{\alpha+1}F,\qquad
 Z_B(s)=q+\frac{s^2}{2(\alpha+1)}F.
\]
In particular,
\[
 sZ_B'(s)=2(Z_B(s)-q).
\]
Moreover, by Proposition~\ref{prop:guide}, we have
$Z_B(s)\in K$ throughout this interval. Set
\[
 V_a(s)=Z_a(s)-Z_B(s).
\]
Notice that as long as $\|Z_a(s)-q\|<R$ and $0<s\leq S_0$,
$\nabla B$ is constant.
Therefore, subtracting the equation for $Z_B$ from
\eqref{eq:rescaling}, we obtain
\[
 V_a''+\frac{\alpha}{s}V_a'
 =-\frac1a\nabla P(Z_a).
\]
Motivated by the Lyapunov function in \eqref{eq:L}, set
\[
 \mathcal R_a(s)=\frac{s^2}{a}P(Z_a)
 +\frac12\|sV_a'+\mu V_a\|^2
 +\frac{\mu(\lambda-\mu)}2\|V_a\|^2.
\]
Next, recalling that $\lambda=\alpha-1$, we have
\begin{align*}
 (sV_a'+\mu V_a)'
 &=sV_a''+(1+\mu)V_a'\\
 &=-(\lambda-\mu)V_a'
   -\frac{s}{a}\nabla P(Z_a).
\end{align*}
Differentiating $\mathcal R_a$ and using the above identity,
we obtain
\begin{align*}
 \mathcal R_a'
 ={}&\frac{2s}{a}P(Z_a)
 +\frac{s^2}{a}\langle\nabla P(Z_a),Z_a'\rangle\\
 &-(\lambda-\mu)s\|V_a'\|^2
 -\frac{s}{a}\langle\nabla P(Z_a),sV_a'+\mu V_a\rangle.
\end{align*}
Since $Z_a'-V_a'=Z_B'$, this gives
\begin{align*}
 \mathcal R_a'
 ={}&\frac{s}{a}\Big(
 2P(Z_a)+\langle\nabla P(Z_a),sZ_B'\rangle
 -\mu\langle\nabla P(Z_a),V_a\rangle\Big)\\
 &-(\lambda-\mu)s\|V_a'\|^2.
\end{align*}
Using $sZ_B'=2(Z_B-q)$ and writing
$V_a=(Z_a-q)-(Z_B-q)$, we conclude that
\begin{align*}
 \mathcal R_a'
 ={}&\frac{s}{a}\Big(
 2P(Z_a)-\mu\langle\nabla P(Z_a),Z_a-q\rangle\Big)\\
 &+\frac{s}{a}(\mu+2)
 \langle\nabla P(Z_a),Z_B-q\rangle\\
 &-(\lambda-\mu)s\|V_a'\|^2\\
 \leq{}&0,
\end{align*}
where the last inequality follows from
\eqref{eq:restart-local-signs}, the fact that $Z_B\in K$,
and our choice of $0<\mu<\lambda$. By the same argument as in \eqref{eq:Lcoercive},
we have
\[
 \|V_a(s)\|+s\|V_a'(s)\|
 \leq C\sqrt{\mathcal R_a(s)},
\]
where $C$ is independent of $a$ and $s$. Next, fix $T>0$ and put $s_a=\sqrt a\,T$. Then
\[
 Z_a(s_a)=X_a(T),\qquad s_a Z_a'(s_a)=T X_a'(T),\qquad
 \frac{s_a^2}{a}=T^2.
\]
By the first assertion of (5.1), $X_a(T)\to X_P(T)$ and
$X_a'(T)\to X_P'(T)$ as $a\downarrow0$. Since
$Z_B(s_a)\to q$ and $s_a Z_B'(s_a)\to0$, it follows that
\[
 \lim_{a\downarrow0}\mathcal R_a(s_a)
 =\mathcal E_q[P,X_P](T).
\]
The right-hand side tends to zero as $T\to\infty$ by Corollary~3.4,
since $X_P(T)\to q$, $T X_P'(T)\to0$, and $T^2P(X_P(T))\to0$. We now show that $Z_a$ remains in the ball of radius $R$
about $q$ throughout $[s_a,S_0]$. Fix $0<r<S_0$ and
$0<\varepsilon<R/3$. First choose $T$ sufficiently large
that
\[
 C\sqrt{\mathcal E_q[P,X_P](T)}<\frac{\varepsilon}{2}.
\]
With this choice of $T$ fixed, take $a>0$ sufficiently
small that
\[
 s_a=\sqrt a\,T<r
 \qquad\text{and}\qquad
 C\sqrt{\mathcal R_a(s_a)}<\varepsilon.
\]

Recall that the estimate
\[
 \|V_a(s)\|+s\|V_a'(s)\|
 \le C\sqrt{\mathcal R_a(s)}
\]
follows directly from the definition of $\mathcal R_a$
and the nonnegativity of $P$. In particular, it holds
regardless of whether $Z_a(s)$ lies in the ball.
Applying this estimate at $s=s_a$, we obtain
\begin{align*}
 \|Z_a(s_a)-q\|
 &\le \|Z_B(s_a)-q\|+\|V_a(s_a)\|\\
 &<\frac{R}{3}+\varepsilon
 <\frac{2R}{3}.
\end{align*}

Now suppose that $Z_a$ leaves the
ball before or at time $S_0$. Let $\tau\in(s_a,S_0]$
be the first time at which
\[
 \|Z_a(\tau)-q\|=R.
\]
Since $Z_a(s)$ lies in the ball for every
$s\in[s_a,\tau)$, the preceding calculation gives
$\mathcal R_a'(s)\le0$ on this interval. Therefore,
for every $s\in[s_a,\tau)$,
\begin{align*}
 \|Z_a(s)-q\|
 &\le \|Z_B(s)-q\|+\|V_a(s)\|\\
 &\le \|Z_B(s)-q\|+C\sqrt{\mathcal R_a(s_a)}\\
 &<\frac{R}{3}+\varepsilon
 <\frac{2R}{3}.
\end{align*}
Letting $s\uparrow\tau$ and using continuity gives
$\|Z_a(\tau)-q\|\le 2R/3$, contradicting the
definition of $\tau$. Thus $\mathcal R_a$ is nonincreasing throughout
$[s_a,S_0]$. Since $s_a<r$, we conclude that
\[
 \sup_{r\le s\le S_0}
 \bigl(\|V_a(s)\|+s\|V_a'(s)\|\bigr)
 \le C\sqrt{\mathcal R_a(s_a)}
 <\varepsilon.
\]
Since $\varepsilon$ is arbitrary and $s\geq r>0$,
we conclude that
\[
 Z_a\longrightarrow Z_B
 \quad\text{in } C^1([r,S_0])
 \qquad\text{as }a\downarrow0.
\]
In particular,
\[
 (Z_a(S_0),Z_a'(S_0))
 \longrightarrow
 (Z_B(S_0),Z_B'(S_0)).
\]
It remains to extend this convergence to $[S_0,s_*]$. Let $\widetilde Z_a$ solve the equation for $B$
alone on $[S_0,s_*]$ with initial data
\[
 \widetilde Z_a(S_0)=Z_a(S_0),\qquad
 \widetilde Z_a'(S_0)=Z_a'(S_0).
\] Since $S_0>0$ and $\nabla B$ is globally Lipschitz,
continuous dependence on the initial data gives
$\widetilde Z_a\to Z_B$ in $C^1([S_0,s_*])$. By \eqref{eq:excursion},
$Z_B([S_0,s_*])$ is a compact subset of $\intr K$. Hence for all
sufficiently small $a$ the new solutions stay in $\intr K$, where
$\nabla P=0$ and by uniqueness
coincide with $Z_a$. This proves \eqref{eq:twoscales}.
The strict crossing at $s_*$ and $s_*/\sqrt a\to\infty$ give
\eqref{eq:late}.
\end{proof}

\begin{remark}
For any fixed $T$ we can
make the change on $[0,T]$ arbitrarily small. On the other hand,
the time at which we observe the new horizontal motion is $s_*/\sqrt a$,
which goes to infinity as $a\downarrow0$.
\end{remark}

\section{Completion of Proofs for $1<\alpha<3$}\label{sec:ray}
We prove Theorem~\ref{thm:escape} and \ref{thm:main} for $1<\alpha<3$. We start by explaining how to preserve
the horizontal motion obtained at earlier stages.
\subsection{Preserving the Earlier Horizontal motion}\label{sec:preserve}
Recall that we construct the
potentials $P_1,P_2,\ldots$ successively. Each $P_n$ is obtained
by perturbing $P_{n-1}$ using the building blocks introduced
earlier. We want to make sure that the properties
established at earlier stages remain valid when we run the
Nesterov flow for $P_n$. For instance, suppose that the trajectory associated with $P_1$
satisfies
\[
 \sigma_1 x_{P_1}(t_1)>\rho_1.
\]
When constructing $P_2$, we want to generate additional horizontal
motion while ensuring that the trajectory associated with $P_2$
still satisfies
\[
 \sigma_1 x_{P_2}(t_1)>\rho_1.
\]
More generally, after passing to the limiting potential $P$, we
want to make sure that the associated trajectory retains all the
properties established inductively, namely,
\[
 \sigma_j x_P(t_j)>\rho_j,\qquad j\ge1.
\]
Recall that Lemma~\ref{lem:regular}
says that if the gradients of two potentials are sufficiently
close in the uniform norm, then their corresponding trajectories
with the same initial data remain close in $C^1$ on any fixed
finite time interval. In particular, if the trajectory associated
with $P_1$ satisfies a strict inequality at time $t_1$, then we
still have room to perturb $P_1$ while preserving this inequality
at the same time $t_1$. 

Suppose that at the end of step $n-1$, we have chosen
$\delta_{n-1}>0$ sufficiently small so that whenever we
perturb the potential $P_{n-1}$ by adding a function $\Delta$
satisfying
\begin{equation}
\label{eq:robust}
 \|\nabla(P_{n-1}+\Delta)-\nabla P_{n-1}\|_\infty
 =\|\nabla\Delta\|_\infty<\delta_{n-1},
\end{equation}
the trajectory associated with the perturbed potential
$P_{n-1}+\Delta$ still satisfies all the previously
established inequalities, namely,
\begin{equation}
\label{eq:crossing}
   \sigma_j x_{P_{n-1}+\Delta}(t_j)>\rho_j,
 \qquad 1\le j\le n-1.
\end{equation}

At step zero, there are no inequalities to preserve, and we
simply take $\delta_0=1$ and at each step, we additionally require that \(\delta_n \leq \delta_{n-1}/4\). We now construct $P_n=P_{n-1}+\Delta_n$ by choosing the
perturbation $\Delta_n$ sufficiently small to satisfy
\begin{equation}\label{eq:budget}
 \|\nabla\Delta_n\|_\infty<\delta_{n-1}/4,\qquad
 \|D^k\Delta_n\|_\infty\le2^{-n}
 \qquad(1\le k\le n+2).
\end{equation}
\begin{lemma}\label{lem:limit}
Suppose that the finite-stage potentials in \eqref{eq:finite}
satisfy \eqref{eq:crossing}--\eqref{eq:budget} and that
$\bigcap_{n\ge0}K_n\ne\emptyset$. Then
\[
 P=P_0+\sum_{n=1}^\infty\Delta_n
\]
is a smooth convex function with bounded derivatives of every
positive order, and
\[
 \argmin P=\{P=0\}=\bigcap_{n\ge0}K_n.
\]
Moreover, the trajectory associated with the limiting potential
$P$ preserves all the horizontal crossings obtained at the
finite stages, namely,
\[
 \sigma_j x_P(t_j)>\rho_j
 \qquad\text{for every }j\ge1.
\]
\end{lemma}
\begin{proof}
Choose $z_*\in\bigcap_{n\ge0}K_n$. Since $P_n(z_*)=0$ for
every $n\ge0$, we have
\[
 \Delta_n(z_*)=P_n(z_*)-P_{n-1}(z_*)=0.
\]
It follows from the mean value theorem and \eqref{eq:budget}
that
\[
 |\Delta_n(w)|
 \le \|\nabla\Delta_n\|_\infty\|w-z_*\|
 \le 2^{-n}\|w-z_*\|.
\]
Therefore, the series converges uniformly on compact
subsets of $\R^2$. Moreover, for each fixed $k\ge1$, \eqref{eq:budget} gives
\[
 \|D^k\Delta_n\|_\infty\le 2^{-n}
 \qquad\text{for all sufficiently large }n.
\]
Since the finitely many remaining terms have bounded
derivatives of every positive order, the series of $k$th
derivatives converges uniformly on $\R^2$. Thus
$P\in C^\infty(\R^2)$ and all its derivatives of positive
order are globally bounded. The pointwise limit of convex functions remains convex and we have the following for its zero set
\[
 \argmin P=\{P=0\}=\bigcap_{n\ge0}K_n.
\]

It remains to show that the trajectory associated with $P$
preserves all the horizontal crossings obtained at the finite
stages. Fix $n\ge1$. By \eqref{eq:budget} and the choice of
$\delta_j$, we have
\[
 \|\nabla P-\nabla P_n\|_\infty
 \le \sum_{j=n+1}^\infty\|\nabla\Delta_j\|_\infty
 \le \frac14\sum_{j=n}^\infty\delta_j
 \le \frac{\delta_n}{3}<\delta_n.
\]
Since $\nabla P$ is globally Lipschitz, applying
\eqref{eq:crossing} and \eqref{eq:robust} with $n$ replaced by $n+1$ and $\Delta=P-P_n$ gives
\[
 \sigma_j x_P(t_j)>\rho_j
 \qquad(1\le j\le n).
\]
Since $n$ was arbitrary, the conclusion follows.
\end{proof}
\subsection{A Smooth Potential with an Escaping Trajectory}
\begin{proof}[Proof of Theorem \ref{thm:escape} for $1<\alpha<3$]
We start with \eqref{eq:halfstrip} and use \eqref{eq:finite}
with $\sigma_n=1$ and no wall in the $x$-direction except the
one already in $P_0$. Suppose $P_{n-1}$ has been constructed with $
K_{n-1}=\arg\min P_{n-1}
=[1,\infty)\times I_{n-1}$.
By Corollary~\ref{cor:finite}
$q=\lim_{t\to\infty}X_{P_{n-1}}(t) \in K_{n-1}$. Next, choose
\[
 \rho_n>\max\{n,q_x\},
\]
and choose $c_n$ by \eqref{eq:center} in $I_{n-1}$. At the first
step we have $q=(2,1)$ and take $c_1=1/2$, and we apply Proposition~\ref{prop:restart}
with $b=\rho_n$ by choosing $m_n>0$ sufficiently small. Next take
\begin{equation}\label{eq:radii}
 0<r_n<\min\bigl\{m_n,2^{-n-2},
                         \dist(c_n,\partial I_{n-1})\bigr\},
 \qquad I_n=[c_n-r_n,c_n+r_n].
\end{equation}

We now choose the coefficients in \eqref{eq:finite}. Since
$m_n$ and $r_n$ are fixed, Lemmas~\ref{lem:wall} and~\ref{lem:layer}
allow us to impose half of each bound in \eqref{eq:budget}
on each of the two summands separately.
First choose $a_n>0$ sufficiently small to meet its share of
these bounds and to obtain a time $t_n\ge t_{n-1}+1$ with
\[
 x_{P_{n-1}+a_nB_{1,c_n,m_n}}(t_n)>\rho_n
\]
by Proposition~\ref{prop:restart}. With this time fixed, write
\[
 \widetilde P_n=P_{n-1}+a_nB_{1,c_n,m_n}
 \qquad\text{and}\qquad
 \varepsilon_n=\frac12\bigl(x_{\widetilde P_n}(t_n)-\rho_n\bigr)>0.
\]
We now perturb $\widetilde P_n$ once more by adding the wall
potential
\[
 P_n=\widetilde P_n+\gamma_n W_{r_n}(y-c_n).
\]
Since $t_n$ is fixed and
\[
 \|\nabla P_n-\nabla\widetilde P_n\|_\infty
 =\gamma_n\|W_{r_n}'\|_\infty\to0
 \qquad\text{as }\gamma_n\downarrow0,
\]
Lemma~\ref{lem:regular} allows us to choose $\gamma_n>0$
sufficiently small so that
\[
 \sup_{0\leq t\leq t_n}
 \|X_{P_n}(t)-X_{\widetilde P_n}(t)\|<\varepsilon_n.
\]
In particular,
\[
 x_{P_n}(t_n)>
 x_{\widetilde P_n}(t_n)-\varepsilon_n
 =\rho_n+\varepsilon_n>\rho_n.
\]
By taking $\gamma_n$ sufficiently small, we may also ensure that
\[
 \gamma_n\|W_{r_n}'\|_\infty<\frac{\delta_{n-1}}8,
 \qquad
 \gamma_n\|W_{r_n}^{(k)}\|_\infty\leq 2^{-n-1}
 \quad(1\leq k\leq n+2).
\]
Thus both \eqref{eq:crossing} and \eqref{eq:budget} hold for
$P_n$. We then choose $\delta_n$ as in
Section~\ref{sec:preserve}. This completes the induction. By construction, the intervals $I_n$ shrink to a single point $y_*$.
By Lemma~\ref{lem:limit}, the limiting potential $P$ satisfies
\[
 \argmin P=[1,\infty)\times\{y_*\},\qquad x_P(t_n)>n.
\]
Since $\partial_x P\le0$, we have $x_P'(t)\ge0$, and therefore
$x_P(t)\to\infty$. By Lemma~\ref{lem:energy},
$P(X_P(t))\to0$ and $X_P'(t)\to0$. To see what happens to
the vertical coordinate, fix $i\ge1$. We have
\[
 0\le\gamma_i W_{r_i}(y_P(t)-c_i)\le P(X_P(t))\to0 .
\]
Thus $\dist(y_P(t),I_i)\to0$, and
$\limsup_{t\to\infty}|y_P(t)-y_*|\le2r_i$. Letting $i\to\infty$
gives $y_P(t)\to y_*$. 

Finally, note that the minimizer set of $P$ is
$[1,\infty)\times\{y_*\}$, whereas in
Theorem~\ref{thm:escape} we would like the minimizer set to be
$[1,\infty)\times\{0\}$. Thus, it remains to normalize the position
of the ray while keeping the initial point $(2,1)$. A simple
vertical translation of the potential would move the minimizing
ray to the desired position. Put $\ell=1-y_*$ and define
\begin{equation}\label{eq:ray-normalize}
 T(x,y)=(2+\ell(x-2),y_*+\ell y),\qquad
 f(x,y)=\ell^{-2}P(T(x,y))+h_1(1-x).
\end{equation}
Notice that $T(2,1)=(2,1)$ and that
\[
 T^{-1}(x,y)=
 \left(2+\frac{x-2}{\ell},\frac{y-y_*}{\ell}\right).
\]
Thus, the transformation $T^{-1}$ moves the minimizing ray
onto the horizontal axis while preserving the initial point. It follows that
\[
 \argmin f=[1,\infty)\times\{0\}.
\]

We next verify that the corresponding Nesterov trajectory
has the desired properties. Set
\[
 Z(t)=T^{-1}X_P(t)
 =\left(2+\frac{x_P(t)-2}{\ell},
             \frac{y_P(t)-y_*}{\ell}\right).
\]
Clearly, $Z(0)=(2,1)$ and $\dot Z(0)=0$. Since $x_P(t)\ge x_P(0)=2$, the first coordinate of $Z(t)$
is at least $2$. Thus both the additional wall and its gradient
vanish along $Z$. By the chain rule, we obtain
\begin{align*}
 \ddot Z(t)+\frac{\alpha}{t}\dot Z(t)+\nabla f(Z(t))
 &=\frac{1}{\ell}\left(
 \ddot X_P(t)+\frac{\alpha}{t}\dot X_P(t)
 +\nabla P(X_P(t))\right)\\
 &=0.
\end{align*}
By uniqueness, $Z$ is the regular trajectory associated with $f$.
\end{proof}

\subsection{A Bounded Nonconvergent Trajectory}\label{sec:limit}
We now prove Theorem~\ref{thm:main} for $1<\alpha<3$.
The main difference from the previous construction is that
at each step we must choose the direction of motion. By alternating
these directions, we will force the trajectory to visit arbitrarily
small neighborhoods of both endpoints of a segment infinitely often.

\begin{proof}[Proof of Theorem \ref{thm:main} for $1<\alpha<3$]
Start with \eqref{eq:square} and put $L_0=1$.
Suppose $P_{n-1}$ has minimizing rectangle
$K_{n-1}=[-L_{n-1},L_{n-1}]\times I_{n-1}$. Set
\begin{equation}\label{eq:threshold}
 \sigma_n=(-1)^{n+1},\qquad \rho_n=(1-2^{-n})L_{n-1}.
\end{equation}
By Corollary~\ref{cor:finite}, let
$q=\lim_{t\to\infty} X_{P_{n-1}}(t)$.
Next, choose $c_n$ that satisfies \eqref{eq:center}. At the first
step take $c_1=1/4$, which satisfies this condition since
$q_y=1/2$. The slope $m_n>0$ will be chosen separately in cases
(i) and (ii) below. Once $m_n$ is fixed, we choose
$r_n$ and $I_n$ as in \eqref{eq:radii} and set
\begin{equation}\label{eq:lengths}
 \ell_n=\min I_n,\qquad L_n=1-2\ell_n.
\end{equation}
Thus
$1/4<L_n<3/4$ for $n\ge1$ and $L_n<L_{n-1}$. Write $B_n=B_{\sigma_n,c_n,m_n}$. Recall that
$\Delta_n=a_nB_n+\gamma_nW_{r_n}(y-c_n)
+b_nW_{L_n}(x)$. Also recall the bounds in \eqref{eq:budget}
\[
\|\nabla\Delta_n\|_\infty<\frac{\delta_{n-1}}4,
\qquad
\|D^k\Delta_n\|_\infty\le2^{-n},
\quad 1\le k\le n+2.
\]
We require each of the three summands \(F\) to satisfy
\[
\|\nabla F\|_\infty<\frac{\delta_{n-1}}{12},
\qquad
\|D^kF\|_\infty\le\frac{2^{-n}}3.
\]
The triangle inequality then guarantees that \(\Delta_n\) satisfies both original bounds. We distinguish two cases.
\begin{enumerate}[label=\textnormal{(\roman*)},leftmargin=2em,itemsep=3pt,topsep=2pt]
\item If $\sigma_n q_x\le \rho_n$, choose $b$ strictly between $\rho_n$
and $L_{n-1}$ and choose $m_n$ sufficiently small that conditions in Proposition~\ref{prop:restart} are satisfied,
and then choose $r_n$ as in \eqref{eq:radii}. We can then take $a_n>0$ small
enough to satisfy \eqref{eq:budget} and obtain a time
$t_n\ge t_{n-1}+1$ with
$\sigma_n x_{P_{n-1}+a_nB_n}(t_n)>b>\rho_n$.

\item If $\sigma_n q_x>\rho_n$, choose $t_n\ge t_{n-1}+1$
with $\sigma_n x_{P_{n-1}}(t_n)>\rho_n$. Choose any $0<m_n<1$
and $r_n$ satisfying \eqref{eq:radii}. By Lemma~\ref{lem:regular}, we 
take $a_n>0$ small enough to preserve the strict inequality
and satisfy the \eqref{eq:budget} bounds.
\end{enumerate}
In both cases, we have obtained a time $t_n\ge t_{n-1}+1$
such that
\[
 \sigma_n x_{\widetilde P_n}(t_n)>\rho_n,
 \qquad \widetilde P_n=P_{n-1}+a_nB_n.
\]
With $t_n$ fixed, set $\varepsilon_n=\frac12\bigl(
 \sigma_n x_{\widetilde P_n}(t_n)-\rho_n\bigr)>0$. We now add the two coordinate walls by setting
\[
 P_n=\widetilde P_n+\gamma_n W_{r_n}(y-c_n)+b_nW_{L_n}(x).
\]
Since both wall potentials are $1$-Lipschitz, we have
\[
 \|\nabla P_n-\nabla\widetilde P_n\|_\infty
 \le \gamma_n+b_n.
\]
By Lemma~\ref{lem:regular}, we may therefore choose
$\gamma_n,b_n>0$ sufficiently small that
\[
 \sup_{0\le t\le t_n}
 \|X_{P_n}(t)-X_{\widetilde P_n}(t)\|<\varepsilon_n.
\]
In particular,
\[
 \sigma_n x_{P_n}(t_n)
 >\sigma_n x_{\widetilde P_n}(t_n)-\varepsilon_n
 =\rho_n+\varepsilon_n>\rho_n.
\]
By \eqref{eq:rectangles}, the resulting minimizer set is exactly
$K_n=[-L_n,L_n]\times I_n$. Finally, we choose $\delta_n$
as in Section~\ref{sec:preserve}. This completes the induction. Next, the intervals $I_n$ intersect a unique point $y_*$. We have
$\ell_n\to y_*$ and $L_n\to L_*=1-2y_*>0$. By
Lemma~\ref{lem:limit}, the limiting potential $P$ is smooth
and convex, has bounded derivatives of every positive order, and
satisfies
\[
 \argmin P=K_*=[-L_*,L_*]\times\{y_*\},\qquad
 \sigma_n x_P(t_n)>\rho_n\quad(n\ge1).
\]
Since $P\ge P_0$, it is coercive. Thus $X_P$ is bounded and
Lemma~\ref{lem:energy} implies that its distance to $K_*$ and
its velocity tend to zero. Since $\rho_n\to L_*$ and the signs
alternate, we obtain
\[
 \limsup_{t\to\infty} x_P(t)=L_*,\qquad
 \liminf_{t\to\infty} x_P(t)=-L_* .
\]
For every $\xi\in(-L_*,L_*)$ and all sufficiently large $n$,
the values $x_P(t_n)$ and $x_P(t_{n+1})$ lie on opposite sides
of $\xi$. By continuity, there exists
$\tau_n\in(t_n,t_{n+1})$ such that $x_P(\tau_n)=\xi$.
Since $\tau_n\to\infty$ and $y_P(\tau_n)\to y_*$,
every interior point of the segment is an accumulation point. Finally, let
$z_*=(0,y_*)$ and define
\begin{equation}\label{eq:normalize}
 f(w)=L_*^{-2}P(z_*+L_*w),\qquad
 X(t)=L_*^{-1}(X_P(t)-z_*).
\end{equation}
By the chain rule we get \eqref{eq:ode}.
By \eqref{eq:lengths}, the initial height is
$(1/2-y_*)/L_*=1/2$, and the minimizing segment has length
$2$. This completes
the proof for $1<\alpha<3$.
\end{proof}

\section{The Case of Small Damping $0<\alpha \le 1$}\label{sec:small-damping}

In this Section, we complete the proofs of Theorems~\ref{thm:main} and \ref{thm:escape} for $0<\alpha\leq1$. Set
\[
 Q(x,y)=h_1\!\left(y-\frac14-\frac{x}{16}\right).
\]
Geometrically, \(Q\) is a single tilted wall whose boundary is the line $y=\frac14+\frac{x}{16}$. Thus, whenever the wall is active, it pushes the trajectory downward and to the right. The purpose of this wall is to generate an initial horizontal velocity. By Lemma~\ref{lem:wall}, the potentials below are smooth and convex, with bounded
derivatives of every positive order. We use Lemmas~\ref{lem:regular} and~\ref{lem:energy}, both
of which hold for every $\alpha>0$.

\begin{proof}[Proof of Theorem \ref{thm:main} for $0<\alpha\le 1$]
For $a\geq 0$ let
\[
 F_a(x,y)=W_1(x)+W_0(y)+aQ(x,y).
\]
This function vanishes precisely on $[-1,1]\times\{0\}$.
Let $X_{F_a}=(x_a,y_a)$ start from rest at $(0,1/2)$, and denote its
mechanical energy by $E_a$. For $a=0$ we have $x_0(t)\equiv 0$ and
$E_0(t)\to 0$. Fix $T>0$ such that $E_0(T)<h_1(1/8)$.
Since $\|\nabla F_a-\nabla F_0\|_\infty=a\|\nabla Q\|_\infty\to 0$,
Lemma~\ref{lem:regular} and local uniform convergence of $F_a$ to $F_0$ allow us
to fix $a>0$ so small that
\[
 |x_a(t)|<1\quad(0\leq t\leq T),\qquad E_a(T)<h_1(1/8).
\]
On $(0,T]$ the momentum $p(t)=t^\alpha x_a'(t)$ satisfies
\[
 p'(t)=\frac{a}{16}t^\alpha h_1'\!\left(y_a(t)-\frac14-
 \frac{x_a(t)}{16}\right)\geq 0.
\]
The inequality is strict for all sufficiently small positive times,
so $p(T)>0$. For $t\geq T$, Lemma~\ref{lem:energy} gives
$|x_a(t)|<2$ and $|y_a(t)|<1/8$. Thus
$y_a(t)-1/4-x_a(t)/16<0$, and the tilted wall remains inactive.

For $t\geq T$, the horizontal motion satisfies
\[
 \ddot x_a(t)+\frac{\alpha}{t}\dot x_a(t)
 +W_1'(x_a(t))=0.
\]
To apply \cite[Proposition~4.1]{CabotEnglerGadat2009},
we set $z(s)=x_a(T+s)$. Then
\[
 \ddot z(s)+\frac{\alpha}{T+s}\dot z(s)+W_1'(z(s))=0,
 \qquad \dot z(0)>0.
\]
Since $\argmin W_1=[-1,1]$ and
\[
 \int_0^\infty
 \exp\left(-\int_0^s\frac{\alpha}{T+r}\,dr\right)ds
 =\int_0^\infty\left(\frac{T}{T+s}\right)^\alpha ds
 =\infty,
\]
their proposition gives $\omega(x_a)\supseteq[-1,1]$.
On the other hand, Lemma~\ref{lem:energy} implies that
$y_a(t)\to0$ and
$\operatorname{dist}(x_a(t),[-1,1])\to0$.
Therefore,
\[
 \omega(X_{F_a})=[-1,1]\times\{0\}.
\]
\end{proof}
\begin{proof}[Proof of Theorem \ref{thm:escape} for $0<\alpha\le 1$]
For the escaping example, we simply remove the wall on the right
and consider the potential
\[
 f(x,y)=h_1(1-x)+W_0(y)+Q(x,y).
\]
Since all three terms are nonnegative and $Q$ vanishes on
$[1,\infty)\times\{0\}$, we have
\[
 \argmin f=\{f=0\}=[1,\infty)\times\{0\}.
\]
Let $X=(x,y)$ denote the regular trajectory associated with $f$
starting from rest at $(2,1)$. Notice that the horizontal
component of the force satisfies
\[
 -\partial_x f(x,y)
 =h_1'(1-x)+\frac{1}{16}
 h_1'\left(y-\frac14-\frac{x}{16}\right)\geq0.
\]
Moreover, at the initial point we have
\[
 -\partial_x f(2,1)
 =\frac{1}{16}h_1'\left(\frac58\right)>0.
\]
Thus, the tilted wall generates horizontal motion toward the
right. Indeed, by the momentum identity \eqref{eq:momentum},
\[
 \frac{d}{dt}\left(t^\alpha\dot x(t)\right)
 =-t^\alpha\partial_x f(X(t))\geq0.
\]
Since the horizontal force is strictly positive at the initial
point, by continuity there exists $T>0$ such that
\[
 c:=T^\alpha\dot x(T)
 =-\int_0^T s^\alpha\partial_x f(X(s))\,ds>0.
\]
By monotonicity of the horizontal momentum, we obtain
\[
 t^\alpha\dot x(t)\geq c>0
 \qquad\text{for every }t\geq T.
\]
Integrating this inequality gives
\[
 x(t)\geq x(T)+c\int_T^t s^{-\alpha}\,ds.
\]
Since $0<\alpha\leq1$, the integral on the right-hand side
diverges as $t\to\infty$, and hence
\[
 x(t)\to+\infty.
\]

On the other hand, by Lemma~\ref{lem:energy},
\[
 \frac12\|\dot X(t)\|^2+f(X(t))\to0.
\]
In particular,
\[
 0\leq W_0(y(t))\leq f(X(t))\to0.
\]
Since $W_0$ is coercive and has a unique minimizer at the
origin, we conclude that $y(t)\to0$. This proves
\eqref{eq:escape}.
\end{proof}
\bibliography{refs}
\bibliographystyle{plain}
\end{document}